\documentclass[12pt, a4paper,reqno]{amsart}
\usepackage{amsthm}
\usepackage{mathtools}
{\theoremstyle{definition}
\newtheorem{dfn}{Definition}[section]}
\newtheorem{prop}[dfn]{Proposition}

\newtheorem{thm}[dfn]{Theorem}

\theoremstyle{definition}
\newtheorem{rem}[dfn]{Remark}
\newtheorem{lem}[dfn]{Lemma}
\newtheorem{cor}[dfn]{Corollary}

{\theoremstyle{definition}
}

\usepackage[top=30truemm,bottom=30truemm,left=35truemm,right=35truemm]{geometry}
\usepackage{amsmath,amssymb,amscd,bm,graphicx,tikz-cd,upgreek,dsfont,amsfonts,tikz,enumitem}
\usetikzlibrary{cd}
\usepackage[all]{xy}
\usepackage[colorlinks=true,
    citecolor=green(pigment),
    linkcolor=alizarin,
    urlcolor=denim]{hyperref}
    
\definecolor{alizarin}{rgb}{0.82, 0.1, 0.26}
\definecolor{azure(colorwheel)}{rgb}{0.0, 0.5, 1.0}
\definecolor{blue(pigment)}{rgb}{0.2, 0.2, 0.6}
\definecolor{denim}{rgb}{0.08, 0.38, 0.74}
\definecolor{mint}{rgb}{0.24, 0.71, 0.54}
\definecolor{parisgreen}{rgb}{0.31, 0.78, 0.47}
\definecolor{persiangreen}{rgb}{0.0, 0.65, 0.58}
\definecolor{seagreen}{rgb}{0.18, 0.55, 0.34}
\definecolor{shamrockgreen}{rgb}{0.0, 0.62, 0.38}
\definecolor{green(pigment)}{rgb}{0.0, 0.65, 0.31}

\usepackage{mathrsfs}

\usepackage{setspace}
\newcommand{\marginparstretch}{0.6}
\let\oldmarginpar\marginpar
\renewcommand\marginpar[1]{\-\oldmarginpar[\framebox{\setstretch{\marginparstretch}\begin{minipage}{\marginparwidth}{\raggedleft\tiny #1}\end{minipage}}]{\framebox{\setstretch{\marginparstretch}\begin{minipage}{\marginparwidth}{\raggedright\tiny #1}\end{minipage}}}}

\usepackage{scalerel,stackengine}
\stackMath
\newcommand\reallywidecheck[1]{%
\savestack{\tmpbox}{\stretchto{%
   \scaleto{%
    \scalerel*[\widthof{\ensuremath{#1}}]{\kern-.6pt\bigwedge\kern-.6pt}%
    {\rule[-\textheight/2]{1ex}{\textheight}}
   }{\textheight}%
}{0.5ex}}%
\stackon[1pt]{#1}{\scalebox{-1}{\tmpbox}}%
}
\def\ang<#1>{\langle #1 \rangle}
\def\bigang<#1>{\left\langle #1 \right\rangle}

\numberwithin{equation}{section}

\newcommand{\Hom}{\operatorname{Hom}}
\newcommand{\ext}{\operatorname{ext}}
\newcommand{\Ext}{\operatorname{Ext}}

\newcommand{\RHom}{\operatorname{{\mathbf R}Hom}}
\newcommand{\End}{\operatorname{End}}

\newcommand{\Aut}{\operatorname{Aut}}

\newcommand{\Db}{\operatorname{D}^{\mathrm{b}}}

\newcommand{\id}{\operatorname{id}}

\usepackage{euscript}
\newcommand{\sP}{\EuScript{P}}

\newcommand{\Image}{\operatorname{Im}}
\newcommand{\Real}{\operatorname{Re}}

\newcommand{\Stab}{\operatorname{Stab}}

\newcommand{\Br}{\operatorname{Br}}

\newcommand{\cC}{\mathcal{C}}
\newcommand{\cD}{\mathcal{D}}

\newcommand{\cM}{\mathcal{M}}

\newcommand{\cO}{\mathcal{O}}
\newcommand{\cP}{\mathcal{P}}

\newcommand{\cU}{\mathcal{U}}

\newcommand{\bC}{\mathbb{C}}

\newcommand{\bG}{\mathbb{G}}

\newcommand{\bP}{\mathbb{P}}
\newcommand{\bQ}{\mathbb{Q}}
\newcommand{\bR}{\mathbb{R}}

\newcommand{\bZ}{\mathbb{Z}}

\newcommand{\simto}{\xrightarrow{\sim}}

\tikzset{
        DB/.style={circle,draw=black,circle,fill=white,inner sep=0pt, minimum size=4pt},
        DW/.style={circle,draw=black,fill=black,inner sep=0pt, minimum size=4pt},
        cvertex/.style={circle,draw=black,fill=white,inner sep=1pt,outer sep=3pt},
        vertex/.style={circle,fill=black,inner sep=1pt,outer sep=3pt},
        star/.style={circle,fill=yellow,inner sep=0.75pt,outer sep=0.75pt},
        tvertex/.style={inner sep=1pt,font=\scriptsize},
pvertex/.style={circle,inner sep=1pt,outer sep=2pt,font=\scriptsize},
        gap/.style={inner sep=0.5pt,fill=white}
}

\makeatletter
\newcommand*{\defeq}{\mathrel{\rlap{%
                     \raisebox{0.3ex}{$\m@th\cdot$}}%
                     \raisebox{-0.3ex}{$\m@th\cdot$}}%
                     =}
\makeatother

\makeatletter
\renewcommand{\subsection}{\@startsection{subsection}{2}{\z@}%
  {.5\linespacing\@plus.7\linespacing}%
  {.15\linespacing}%
  {\normalfont\bfseries}}
\makeatother

\begin{document}
\title[Stability conditions on twisted K3 surfaces]{Connected components of spaces of stability
conditions on twisted K3 surfaces}
\author[G.~Ouchi]{Genki Ouchi}

\address{G.~Ouchi, Department of Mathematics, Faculty of Science, Hokkaido University, Kita 10, Nishi 8, Kita-Ku, Sapporo, Hokkaido, 060-0810, Japan}
\email{genki.ouchi@math.sci.hokudai.ac.jp}

\subjclass[2020]{Primary 14F08, Secondary 14J28, 14D20}
\keywords{Bridgeland stability conditions, twisted K3 surfaces,
derived categories, autoequivalences}

\begin{abstract}
We prove that, for any complex projective twisted K3 surface,
the autoequivalence group of its derived category
acts transitively on the connected components of
the space of Bridgeland stability conditions.
\end{abstract}

\maketitle{}

\section{Introduction}

\subsection{Background and main result}
Bridgeland \cite{bridgeland-stability} introduced stability
conditions on a triangulated category $\cD$.
The space $\Stab(\cD)$ of stability conditions on $\cD$
has a natural complex manifold structure, and the
autoequivalence group $\Aut \cD$ acts on it.
The topology of $\Stab(\cD)$ is closely related to
the structure of $\Aut \cD$.

Let $X$ be a K3 surface.
We write $\Stab(X)$ for the space of stability conditions
on $\Db(X)$.
Bridgeland \cite{bridgeland-k3} constructed a distinguished
connected component $\Stab^\dagger(X)$ of $\Stab(X)$
containing all geometric stability conditions.
Let $\Aut_0 \Db(X)$ be the subgroup of $\Aut \Db(X)$
consisting of autoequivalences acting trivially
on the Mukai lattice $H^*(X,\bZ)$.
We denote by $\Aut_0^\dagger \Db(X)$ the subgroup
of $\Aut_0 \Db(X)$ preserving $\Stab^\dagger(X)$.

\begin{thm}[{\cite[Theorem~1.1]{bridgeland-k3}}]
The map
\[
\pi\colon\Stab^\dagger(X)\to\cP_0^+(X),
\quad (Z,\sP)\mapsto Z
\]
is a covering map.
The group of deck transformations of $\pi$ is naturally
isomorphic to $\Aut_0^\dagger \Db(X)$.
\end{thm}

Bridgeland \cite[Conjecture~1.2]{bridgeland-k3}
conjectured that $\Aut \Db(X)$ preserves
$\Stab^\dagger(X)$ and that $\Stab^\dagger(X)$
is simply connected.
Bayer and Bridgeland \cite{bayer-bridgeland}
proved this conjecture for K3 surfaces of Picard number one.
To state their result, we set
\[
\Stab^*(X)\defeq
\bigcup_{\Phi\in\Aut \Db(X)}
\Phi_*(\Stab^\dagger(X)).
\]

\begin{thm}[{\cite[Theorem~1.3]{bayer-bridgeland}}]\label{theorem:bayer-bridgeland}
If $X$ has Picard number one, then $\Stab^*(X)$
is contractible.
\end{thm}

In this paper, we prove that
$\Stab^*(X)=\Stab(X)$
for any K3 surface $X$.
The main result is the following theorem for twisted K3 surfaces.

\begin{thm}\label{theorem:main}
Let $(X,\alpha)$ be a twisted K3 surface.
Then $\Aut_0 \Db(X,\alpha)$ acts transitively on
the connected components of $\Stab(X,\alpha)$.
\end{thm}

In particular, the connectedness of $\Stab(X,\alpha)$
reduces to the preservation of the distinguished component.

\begin{cor}
Let $(X,\alpha)$ be a twisted K3 surface.
If $\Aut\Db(X,\alpha)$ preserves $\Stab^\dagger(X,\alpha)$,
then $\Stab(X,\alpha)$ is connected.
\end{cor}

Combining Theorems~\ref{theorem:bayer-bridgeland}
and~\ref{theorem:main}, we obtain the following.

\begin{cor}
Let $X$ be a K3 surface of Picard number one.
Then $\Stab(X)$ is contractible.
\end{cor}

Recently, Fan, Lee and Li \cite[Theorem~1.3]{FLL}
established a criterion for the contractibility of
$\Stab^\dagger(X,\alpha)$ in terms of the geodesic convexity
of the extended mass functions of spherical objects.
They work more generally with K3 categories
satisfying \cite[Assumption~1.1]{FLL}.
In \cite[Remark~1.4]{FLL}, they announced that they will prove
this convexity for all objects in a forthcoming paper.

\subsection{Outline of the proof}
Let $(X,\alpha)$ be a twisted K3 surface.
Let $\Sigma$ be a connected component of $\Stab(X,\alpha)$
and take a generic stability condition $\sigma\in\Sigma$.
To prove Theorem~\ref{theorem:main}, it suffices to find
a twisted K3 surface $(Y,\beta)$ and a Fourier--Mukai
transform
\[
\Phi\colon\Db(Y,\beta)\simto\Db(X,\alpha)
\]
such that $\Phi_*^{-1}\sigma$ is geometric.
Indeed, we have
\[
\Phi_*(\Stab^\dagger(Y,\beta))=\Sigma.
\]
By the derived Torelli theorem for twisted K3 surfaces
(Theorem~\ref{theorem:twisted-derived-Torelli}),
there exists a Fourier--Mukai transform
$\Psi\colon\Db(Y,\beta)\simto\Db(X,\alpha)$
inducing the same Hodge isometry as $\Phi$ and satisfying
\[
\Psi_*(\Stab^\dagger(Y,\beta))=\Stab^\dagger(X,\alpha).
\]
Setting $\Theta\defeq\Phi\circ\Psi^{-1}$, we obtain
\[
\Theta\in\Aut_0\Db(X,\alpha),\quad
\Theta_*(\Stab^\dagger(X,\alpha))=\Sigma.
\]

To construct $Y$, we consider moduli spaces of
$\sigma$-stable objects with isotropic Mukai vector.
By \cite[Proposition~2.9]{HMS}, for any closed point $x\in X$,
every $\sigma$-stable factor of $\cO_x$ is either spherical
or semi-rigid.
Using Mumford's theorem on zero-cycles, we show that
for some closed point $x\in X$, the skyscraper sheaf
$\cO_x$ has a semi-rigid $\sigma$-stable factor $E$
of phase $\phi$.
In particular, we have $v(E)^2=0$.
For a Mukai vector $v$, we denote by $\cM_\sigma(v,\phi)$
the moduli stack of $\sigma$-semistable objects of Mukai
vector $v$ and phase $\phi$.
Since $\sigma$ is generic, we can choose $v\in\bQ_{>0}v(E)$
such that $\cM_\sigma(v,\phi)$ is nonempty and consists
entirely of $\sigma$-stable objects.
We take $Y$ to be a connected component of its good
moduli space $M_\sigma(v,\phi)$.
A twisted universal family on $Y\times X$ induces
the desired Fourier--Mukai transform $\Phi$.

Since we do not assume that $\sigma$ belongs to
$\Stab^\dagger(X,\alpha)$, we need to establish some
basic properties of $\cM_\sigma(v,\phi)$.
We show that $\cM_\sigma(v,\phi)$ is an open substack
of the moduli stack of universally gluable perfect
$\alpha$-twisted complexes on $X$, is of finite type
over $\bC$ and admits a proper good moduli space.
We use a criterion of Nuer, Tajakka and Tirabassi
\cite[Proposition~2.1]{NTT} based on the work of
Halpern-Leistner and Robotis
\cite{halpern-leistner-robotis-augmented}.
By this criterion, it suffices to establish a suitable
bound on the dimensions of Hom spaces in terms of mass.
Proposition~\ref{proposition:general-mass-bound},
which gives such a bound, is the main technical result
of this paper.
In the proof, we follow the argument in
\cite[Section~2]{baji} and simplify some steps.

\subsection*{Notation and conventions}
Throughout this paper, we work over $\bC$.
All functors between triangulated categories
are assumed to be $\bC$-linear and exact.
For objects $E,F$ in a $\bC$-linear triangulated
category and $i\in\bZ$, we write
\[
\hom(E,F)\defeq\dim_{\bC}\Hom(E,F),\quad
\ext^i(E,F)\defeq\dim_{\bC}\Ext^i(E,F).
\]
We use the term \emph{Fourier--Mukai transform}
for a Fourier--Mukai functor that is an equivalence.
All K3 surfaces are assumed to be projective.

\subsection*{Acknowledgements}

The author was supported by JSPS KAKENHI Grant Numbers
JP25K00906 and JP25K06932.

\subsection*{AI Declaration}
The main result of this paper and its proof were obtained
through many discussions with ChatGPT 6.3 Astra.
ChatGPT was also used to draft parts of the manuscript.
The author has verified the proofs in this paper.

While checking an earlier draft on untwisted K3 surfaces,
ChatGPT pointed out some related arguments in \cite{baji}.
The Hexagon entry for \cite{baji} is marked
``Primarily AI-generated text'' and
``Human understanding: no parts''.
We therefore give proofs of the relevant results
in the case of twisted K3 surfaces.
No result of \cite{baji} is used without proof.

More general versions of
Propositions~\ref{proposition:proper-moduli}
and~\ref{proposition:isotropic-object}
are stated in \cite[Propositions~6.2 and~13.3(a)]{baji},
respectively.
For the proofs of Propositions~\ref{proposition:isotropic-moduli}
and~\ref{proposition:geometric}, see also
Lemma~8.2 and Proposition~7.7 of \cite{baji}, respectively.

\medskip
\noindent\emph{Note added in the second version.}
The preprint of Fan, Lee and Li \cite{FLL} appeared on the arXiv
on the same day as the first version of this paper.
In \cite[Remark~1.4]{FLL}, they announced that they would complete
the proof of the contractibility of the distinguished component
for K3 categories satisfying \cite[Assumption~1.1]{FLL}
in a forthcoming paper.

In his early discussions with ChatGPT 6.3 Astra,
the author obtained proposed proofs of the contractibility
of $\Stab^\dagger(X)$ and its preservation by all
autoequivalences of $\Db(X)$.
The author plans to work through the arguments for
simply connectedness and preservation in the setting
of twisted K3 surfaces and write them up for his own
understanding.
He hopes to make a manuscript available in due course.

\section{Stability conditions on twisted K3 surfaces}
\label{section:Stab-K3}

\subsection{Twisted Mukai lattices}

Let $X$ be a K3 surface.
For $(r,D,s),(r',D',s')\in H^*(X,\bZ)$,
we define the \emph{Mukai pairing} by
\[
((r,D,s),(r',D',s'))
\defeq D\cdot D'-rs'-r's.
\]
We write $v^2\defeq(v,v)$ for $v\in H^*(X,\bZ)$.

Let $\alpha\in\Br(X)$ be a Brauer class.
The pair $(X,\alpha)$ is called a \emph{twisted K3 surface}.
We denote by $\Db(X,\alpha)$ the bounded derived category
of $\alpha$-twisted coherent sheaves on $X$.
A \emph{$B$-field lift} of $\alpha$ is a class
$B\in H^2(X,\bQ)$ satisfying
$\exp(B^{0,2})=\alpha$,
where $B^{0,2}$ is the $(0,2)$-component of $B$.

We fix a $B$-field lift $B$ of $\alpha$.
Following \cite[Section~2]{huybrechts-stellari},
we define the \emph{twisted Mukai lattice}
$\widetilde{H}(X,B,\bZ)$ to be $H^*(X,\bZ)$
equipped with the Mukai pairing and the weight-two
Hodge structure given by
\[
\begin{aligned}
\widetilde{H}^{2,0}(X,B)
&\defeq e^B H^{2,0}(X),\\
\widetilde{H}^{0,2}(X,B)
&\defeq e^B H^{0,2}(X),\\
\widetilde{H}^{1,1}(X,B)
&\defeq e^B\left(
H^0(X,\bC)\oplus H^{1,1}(X)\oplus H^4(X,\bC)
\right).
\end{aligned}
\]
The \emph{algebraic Mukai lattice} of $(X,\alpha)$
with respect to $B$ is
\[
N(X,\alpha)\defeq
\widetilde{H}(X,B,\bZ)\cap
\widetilde{H}^{1,1}(X,B).
\]
It is an even lattice of signature $(2,\rho(X))$,
where $\rho(X)$ denotes the Picard number of $X$.
We set
\[
\Delta(X,\alpha)\defeq
\{\delta\in N(X,\alpha)\mid\delta^2=-2\}.
\]

For an object $E\in\Db(X,\alpha)$,
we define the \emph{twisted Mukai vector} of $E$ by
\[
v^B(E)\defeq
\mathrm{ch}^B(E)\sqrt{\mathrm{td}(X)}
\in N(X,\alpha),
\]
where $\mathrm{ch}^B$ is the twisted Chern character
defined in \cite[Section~1]{huybrechts-stellari}.
When $B$ is clear from the context,
we write $v(E)$ for $v^B(E)$.
By the Hirzebruch--Riemann--Roch theorem, we have
\begin{equation}\label{eq:HRR}
\chi(E,F)=-(v(E),v(F))
\end{equation}
for any $E,F\in\Db(X,\alpha)$.
By \cite[Corollary~2.4]{huybrechts-stellari}
and \eqref{eq:HRR},
the twisted Mukai vector induces an isomorphism
\begin{equation}\label{eq:numerical}
v\colon K_{\mathrm{num}}(X,\alpha)\simto N(X,\alpha),
\end{equation}
where $K_{\mathrm{num}}(X,\alpha)$ denotes the numerical
Grothendieck group of $\Db(X,\alpha)$.
For a closed point $x\in X$, we denote by $\cO_x$
the $\alpha$-twisted skyscraper sheaf at $x$.
We have $v(\cO_x)=(0,0,1)$.

Let $(Y,\beta)$ be another twisted K3 surface.
For an object
\[\cU\in\Db(X\times Y,\alpha^{-1}\boxtimes\beta),\]
we denote by
\[
\Phi_{\cU}\colon\Db(X,\alpha)\to\Db(Y,\beta)
\]
the Fourier--Mukai functor with kernel $\cU$.
By \cite[Theorem~1.1]{CS},
any equivalence between the bounded
derived categories of twisted K3 surfaces is of
Fourier--Mukai type.

We recall the following theorem.

\begin{thm}[{\cite[Proposition~4.3]{huybrechts-stellari}},
{\cite[Theorem~A]{Rei}}]
\label{theorem:twisted-Hodge-isometry}
Let $(X,\alpha)$ and $(Y,\beta)$ be twisted K3 surfaces
with $B$-field lifts $B$ and $B'$ of $\alpha$ and
$\beta$, respectively.
Then any Fourier--Mukai transform
\[
\Phi\colon\Db(X,\alpha)\simto\Db(Y,\beta)
\]
induces an orientation-preserving Hodge isometry
\[
\Phi^H\colon
\widetilde{H}(X,B,\bZ)
\simto
\widetilde{H}(Y,B',\bZ)
\]
satisfying
\[
\Phi^H(v^B(E))=v^{B'}(\Phi(E))
\]
for any $E\in\Db(X,\alpha)$.
\end{thm}

Here, we use the natural orientation of the positive
directions of the twisted Mukai lattice as in
\cite[Example~2.2]{Rei}.

We set
\[
\Aut_0 \Db(X,\alpha)
\defeq
\{\Phi\in\Aut \Db(X,\alpha)\mid
\Phi^H=\id_{\widetilde{H}(X,B,\bZ)}\}.
\]
When $\alpha=1$ and $B=0$, we omit $\alpha$ and $B$
from the notation.

We recall the following version of the Bondal--Orlov
criterion for twisted derived categories.

\begin{lem}\label{lemma:fully-faithful}
Let $X$ and $Y$ be smooth projective varieties and
let $\alpha\in\Br(X)$ and $\beta\in\Br(Y)$.
Let
\[
\Phi\colon\Db(Y,\beta)\to\Db(X,\alpha)
\]
be a Fourier--Mukai functor.
Then $\Phi$ is fully faithful if and only if
the following conditions hold:
\begin{enumerate}
\item For any closed point $y\in Y$, we have
$\Hom(\Phi(\cO_y),\Phi(\cO_y))\simeq\bC$.
\item For any closed points $y,y'\in Y$, we have
\[
\Ext^i(\Phi(\cO_y),\Phi(\cO_{y'}))=0
\]
unless $y=y'$ and $0\leq i\leq\dim Y$.
\end{enumerate}
\end{lem}

\begin{proof}
By \cite[Corollary~6.5]{bergh-schnurer},
there exist a Brauer--Severi variety $P$ over $X$
and a fully faithful functor
$\Psi\colon\Db(X,\alpha)\to\Db(P)$.
By \cite[Theorem~1.1]{CS}, $\Psi$ is a
Fourier--Mukai functor and so is $\Psi\circ\Phi$.
Since $\Psi$ is fully faithful, the assertion follows
by applying \cite[Theorem~2.1]{caldararu}
to $\Psi\circ\Phi$.
\end{proof}

\subsection{Stability conditions}

Let $(X,\alpha)$ be a twisted K3 surface and
$B$ a $B$-field lift of $\alpha$.
For a group homomorphism $Z\colon N(X,\alpha)\to\bC$ and
$E\in\Db(X,\alpha)$, we write $Z(E)\defeq Z(v(E))$.
We fix a norm $\|-\|$ on $N(X,\alpha)_{\bR}$.

\begin{dfn}[{\cite[Definitions~3.3 and~5.1]{bridgeland-stability}},
{\cite[Section~1.2]{kontsevich-soibelman}}]
A \emph{stability condition} on $\Db(X,\alpha)$ is a pair
$\sigma=(Z,\sP)$ consisting of a group homomorphism
$Z\colon N(X,\alpha)\to\bC$, called the \emph{central charge},
and a slicing $\sP$ of $\Db(X,\alpha)$ satisfying
the following conditions.
\begin{enumerate}[label=\textup{(\roman*)}]
\item
For any $\phi\in\bR$ and $0\neq E\in\sP(\phi)$, we have
\[
Z(E)\in\bR_{>0}e^{\mathrm{i}\pi\phi}.
\]
\item (support property)
There exists a constant $C>0$ such that
\[
\|v(E)\|\leq C|Z(E)|
\]
for any $\phi\in\bR$ and $E\in\sP(\phi)$.
\end{enumerate}
\end{dfn}

Let $\sigma=(Z,\sP)$ be a stability condition on
$\Db(X,\alpha)$.
By \cite[Section~1.2]{kontsevich-soibelman},
the support property implies that $\sigma$ is locally finite
in the sense of \cite[Definition~5.7]{bridgeland-stability}.
In particular, $\sP(\phi)$ is an abelian category of finite
length for any $\phi\in\bR$.
A nonzero object $E\in\sP(\phi)$ is called
\emph{$\sigma$-semistable} of phase $\phi$,
and we write $\phi_\sigma(E)\defeq\phi$.
If $E$ is simple in $\sP(\phi)$, it is called
\emph{$\sigma$-stable}.
For an interval $I\subset\bR$, we denote by
$\sP(I)$ the extension-closed subcategory of $\Db(X,\alpha)$
generated by $\sP(\phi)$ for $\phi\in I$.

By the definition of a slicing, for any nonzero object
$E\in\Db(X,\alpha)$, there are real numbers
\[
\phi_1>\cdots>\phi_n
\]
and a sequence
\[
\xymatrix@C=0.4em@R=0.6em{
0_{\ } \ar@{=}[r] & E_0 \ar[rrrr] &&&& E_1 \ar[rrrr] \ar[dll]
&&&& E_2 \ar[rr] \ar[dll] && \ldots \ar[rr] && E_{n-1}
\ar[rrrr] &&&& E_n \ar[dll] \ar@{=}[r] & E_{\ } \\
&&& A_1 \ar@{-->}[ull] &&&& A_2 \ar@{-->}[ull]
&&&&&&&& A_n \ar@{-->}[ull]
}
\]
of exact triangles in $\Db(X,\alpha)$ such that
$0\neq A_k\in\sP(\phi_k)$ for $1\leq k\leq n$.
This sequence is called the \emph{Harder--Narasimhan filtration}
of $E$ with respect to $\sigma$, and the objects $A_1,\ldots,A_n$
are called its \emph{Harder--Narasimhan factors}.
We write
\[
\phi_\sigma^+(E)\defeq\phi_1,\quad
\phi_\sigma^-(E)\defeq\phi_n.
\]
Each $A_k$ admits a Jordan--H\"older filtration in $\sP(\phi_k)$.
The Jordan--H\"older factors of $A_1,\ldots,A_n$ are called
the \emph{stable factors} of $E$ with respect to $\sigma$.
The \emph{mass} of $E$ with respect to $\sigma$ is defined by
\[
m_\sigma(E)\defeq\sum_{k=1}^n|Z(A_k)|.
\]
We set $m_\sigma(0)\defeq 0$.

\begin{rem}\label{remark:stable-factors}
By the support property and the discreteness of
$N(X,\alpha)$,
there exists a constant $\varepsilon>0$ such that
\[
m_\sigma(A)=|Z(A)|\geq\varepsilon
\]
for any $\sigma$-stable object $A$.
In particular, for any $R>0$, the number of $\sigma$-stable factors of an object $E$ with $m_\sigma(E)\leq R$ is uniformly bounded.
\end{rem}

By \cite[Proposition~3.3]{ikeda}, for any exact triangle
\[E\to F\to G\to E[1]\]
in $\Db(X,\alpha)$, we have
\begin{equation}\label{eq:mass-triangle}
m_\sigma(F)\leq m_\sigma(E)+m_\sigma(G).
\end{equation}

As in \cite[Definition~2.5]{HMS},
an object $E\in\Db(X,\alpha)$ is called \emph{spherical}
if
\[
\Ext^i(E,E)\simeq
\begin{cases}
\bC & \text{if } i=0,2,\\
0 & \text{otherwise},
\end{cases}
\]
and \emph{semi-rigid} if $\ext^1(E,E)=2$.
For a $\sigma$-stable object $E\in\Db(X,\alpha)$,
it follows from Serre duality and \eqref{eq:HRR} that
\begin{equation}\label{eq:self-ext}
\ext^1(E,E)=v(E)^2+2.
\end{equation}
In particular, $E$ is spherical if and only if $v(E)^2=-2$,
and semi-rigid if and only if $v(E)^2=0$.

\begin{lem}\label{lemma:orthogonality}
Let $E,F\in\Db(X,\alpha)$ be $\sigma$-stable objects
of the same phase.
Then the following hold.
\begin{enumerate}[label=\textup{(\roman*)}]
\item
If $(v(E),v(F))<0$, then $E\simeq F$.
\item
If $(v(E),v(F))=0$ and $E\not\simeq F$, then
$\RHom(E,F)=0$.
\end{enumerate}
\end{lem}
\begin{proof}
Suppose that $E\not\simeq F$.
By stability, we have
\[
\Ext^i(E,F)=\Ext^i(F,E)=0
\]
for $i\leq 0$.
By Serre duality, we have $\Ext^i(E,F)=0$ for $i\geq 2$.
Hence \eqref{eq:HRR} gives
\[
(v(E),v(F))=-\chi(E,F)
=\ext^1(E,F)\geq 0.
\]
Both assertions follow.
\end{proof}

\subsection{The space of stability conditions}

We denote by $\Stab(X,\alpha)$ the set of stability
conditions on $\Db(X,\alpha)$.
As in \cite[Proposition~8.1]{bridgeland-stability},
we equip $\Stab(X,\alpha)$ with the topology induced
by the generalized metric
\begin{equation}\label{eq:Bridgeland-metric}
d(\sigma,\tau)\defeq
\sup_{E \neq 0}
\left\{
|\phi_\sigma^+(E)-\phi_\tau^+(E)|,
|\phi_\sigma^-(E)-\phi_\tau^-(E)|,
\left|\log\frac{m_\sigma(E)}{m_\tau(E)}\right|
\right\}.
\end{equation}
By the deformation theorem
\cite[Theorem~1.2]{bridgeland-stability},
\cite[Theorem~1.2]{Bay},
the map
\[
\pi\colon\Stab(X,\alpha)\to\Hom_{\bZ}(N(X,\alpha),\bC),
\quad (Z,\sP)\mapsto Z
\]
is a local homeomorphism.

\begin{dfn}
Let $\sigma=(Z,\sP)\in\Stab(X,\alpha)$.
\begin{enumerate}[label=\textup{(\roman*)}]
\item
We say that $\sigma$ is \emph{algebraic} if
$Z(N(X,\alpha))\subset\bQ+\mathrm{i}\bQ$.
\item
Following \cite[Section~1.4]{kontsevich-soibelman},
we say that $\sigma$ is \emph{generic} if, for any two
elements $v,w\in N(X,\alpha)$ which are linearly independent
over $\bQ$, $Z(v)$ and $Z(w)$ are linearly independent
over $\bR$.
\end{enumerate}
\end{dfn}

\begin{rem}\label{remark:generic-stability}
Since $\pi$ is a local homeomorphism, algebraic stability
conditions and generic stability conditions are both
dense in $\Stab(X,\alpha)$.

Let $\sigma\in\Stab(X,\alpha)$ be a generic stability
condition.
If $E,F\in\Db(X,\alpha)$ are $\sigma$-semistable objects
of the same phase, then $v(E)\in\bQ_{>0}v(F)$.
\end{rem}

Let $(Y,\beta)$ be another twisted K3 surface and
$B'$ a $B$-field lift of $\beta$.
An equivalence
\[
\Phi\colon\Db(X,\alpha)\simto\Db(Y,\beta)
\]
induces a homeomorphism
\[
\Phi_*\colon\Stab(X,\alpha)\simto\Stab(Y,\beta)
\]
given by
\[
\Phi_*(Z,\sP)\defeq
(Z\circ(\Phi^H)^{-1},\Phi(\sP)),
\]
where $\Phi(\sP)(\phi)\defeq\Phi(\sP(\phi))$
for $\phi\in\bR$.

\subsection{The distinguished component}\label{subsection:distinguished-component}

A stability condition $\sigma\in\Stab(X,\alpha)$ is called
\emph{geometric} if there exists $\phi\in\bR$ such that,
for any closed point $x\in X$, the skyscraper sheaf
$\cO_x$ is $\sigma$-stable of phase $\phi$.
We denote by $\Stab^\dagger(X,\alpha)$ the connected
component of $\Stab(X,\alpha)$ containing all geometric
stability conditions.
We call it the \emph{distinguished component}.

Using the Mukai pairing, we identify
$\Hom_{\bZ}(N(X,\alpha),\bC)$ with $N(X,\alpha)_{\bC}$
and regard the central charge map as
\[
\pi\colon\Stab(X,\alpha)\to N(X,\alpha)_{\bC}.
\]
Let $\cP(X,\alpha)$ be the open subset of $N(X,\alpha)_{\bC}$
consisting of vectors $\Omega$ such that
$\Real(\Omega)$ and $\Image(\Omega)$ span a positive
definite two-plane.
We denote by $\cP^+(X,\alpha)$ the connected component
of $\cP(X,\alpha)$ containing $e^{B+\mathrm{i}\omega}$
for an ample class $\omega\in\mathrm{NS}(X)_{\bR}$.
We set
\[
\cP_0^+(X,\alpha)\defeq
\cP^+(X,\alpha)\setminus
\bigcup_{\delta\in \Delta(X,\alpha)}\delta^\perp.
\]

We recall the twisted version of Bridgeland's covering
theorem.

\begin{thm}[{\cite[Theorem~1.1]{bridgeland-k3}},
{\cite[Proposition~3.10]{HMS}},
{\cite[Theorem~2.10]{bayer-macri-mmp}}]
\label{theorem:distinguished-covering}
The restriction of the central charge map
\[
\pi\colon\Stab^\dagger(X,\alpha)
\to\cP_0^+(X,\alpha)
\]
is a covering map.
\end{thm}

Finally, we recall the following refinement of the derived
Torelli theorem for twisted K3 surfaces.

\begin{thm}[{\cite[Theorem~0.1]{HS06}},
{\cite[Theorem~2.12]{bayer-macri-mmp}}]
\label{theorem:twisted-derived-Torelli}
Let $(X,\alpha)$ and $(Y,\beta)$ be twisted K3 surfaces
with $B$-field lifts $B$ and $B'$ of $\alpha$ and
$\beta$, respectively.
For any orientation-preserving Hodge isometry
\[
g\colon\widetilde{H}(X,B,\bZ)
\simto\widetilde{H}(Y,B',\bZ),
\]
there exists a Fourier--Mukai transform
\[
\Phi\colon\Db(X,\alpha)\simto\Db(Y,\beta)
\]
such that
\[
\Phi^H=g,\quad
\Phi_*(\Stab^\dagger(X,\alpha))
=\Stab^\dagger(Y,\beta).
\]
\end{thm}

\section{Moduli spaces in arbitrary connected components}
\label{section:moduli}

\subsection{Reduction to geometric stability conditions}

Let $(X,\alpha)$ be a twisted K3 surface and let
$\Sigma$ be a connected component of $\Stab(X,\alpha)$.
We first observe the following consequence of
Theorem~\ref{theorem:twisted-derived-Torelli}.

\begin{prop}\label{proposition:reduction}
Suppose that there exist a twisted K3 surface $(Y,\beta)$,
a Fourier--Mukai transform
\[
\Phi\colon\Db(Y,\beta)\simto\Db(X,\alpha)
\]
and a stability condition $\sigma\in\Sigma$ such that
$\Phi_*^{-1}\sigma$ is geometric.
Then there exists an autoequivalence
$\Theta \in\Aut_0\Db(X,\alpha)$ such that
\[
\Theta_*(\Stab^\dagger(X,\alpha))=\Sigma.
\]
\end{prop}

\begin{proof}
Since $\Phi_*^{-1}\sigma$ is geometric, we have
\[
\Phi_*(\Stab^\dagger(Y,\beta))=\Sigma.
\]
By Theorem~\ref{theorem:twisted-Hodge-isometry},
$\Phi^H$ is an orientation-preserving Hodge isometry.
Applying Theorem~\ref{theorem:twisted-derived-Torelli}
to $\Phi^H$, we obtain a Fourier--Mukai transform
\[
\Psi\colon\Db(Y,\beta)\simto\Db(X,\alpha)
\]
such that
\[
\Psi^H=\Phi^H,\quad
\Psi_*(\Stab^\dagger(Y,\beta))
=\Stab^\dagger(X,\alpha).
\]
Hence $\Theta \defeq\Phi\circ\Psi^{-1}$ satisfies
the desired conditions.
\end{proof}

We shall realize $Y$ as a moduli space
of $\sigma$-stable objects for some $\sigma\in\Sigma$
and $\Phi$ as the Fourier--Mukai transform
associated with a twisted universal family.

\subsection{Moduli spaces of simple and semistable objects}

Let $(X,\alpha)$ be a twisted K3 surface.
An object $E\in\Db(X,\alpha)$ is called \emph{simple}
if $\End(E)\simeq\bC$, and \emph{universally gluable}
if $\Ext^i(E,E)=0$ for any $i<0$.
For any $\sigma\in\Stab(X,\alpha)$,
every $\sigma$-stable object is simple and universally
gluable.

For $v\in N(X,\alpha)$, following
\cite[Definition~7.2]{Per}, we denote by $s\cM(v)$
the moduli stack of simple universally gluable objects
in $\Db(X,\alpha)$ with Mukai vector $v$.
By \cite[Theorem~1.4, Example~6.5,
Remark~6.6 and Lemma~7.3]{Per},
$s\cM(v)$ is a $\bG_m$-gerbe over a smooth algebraic
space $sM(v)$ locally of finite type over $\bC$.
For any closed point $[E]\in sM(v)$, the Kodaira--Spencer
map gives an isomorphism
\[
T_{[E]}sM(v)\simto\Ext^1(E,E).
\]
Hence, by Serre duality and \eqref{eq:HRR}, we have
\begin{equation}\label{eq:dimension-simple-moduli}
\dim_{[E]}sM(v)=\ext^1(E,E)=v^2+2.
\end{equation}

Let $\sigma=(Z,\sP)\in\Stab(X,\alpha)$ and fix
$v\in N(X,\alpha)$ and $\phi\in\bR$ such that
$Z(v)\in\bR_{>0}e^{\mathrm{i}\pi\phi}$.
We denote by $\cM_\sigma(v,\phi)$ the moduli stack
of $\sigma$-semistable objects of Mukai vector $v$
and phase $\phi$.
Let $\cM_\sigma^s(v,\phi)$ be the substack
parametrizing $\sigma$-stable objects.

Our goal in this section is to prove the following proposition.

\begin{prop}\label{proposition:proper-moduli}
The stack $\cM_\sigma(v,\phi)$ is an open substack
of the moduli stack of universally gluable perfect
$\alpha$-twisted complexes on $X$.
It is of finite type over $\bC$ and admits a good
moduli space
\[
\cM_\sigma(v,\phi)\to M_\sigma(v,\phi)
\]
such that $M_\sigma(v,\phi)$ is proper over $\bC$.
\end{prop}

Here, we do not assume that $\sigma$ belongs to
$\Stab^\dagger(X,\alpha)$.
By \cite[Proposition~2.1]{NTT}, which is a consequence
of the results of Halpern-Leistner and Robotis
\cite{halpern-leistner-robotis-augmented},
the proof of Proposition~\ref{proposition:proper-moduli}
reduces to the following estimate.

\begin{prop}\label{proposition:mass-bound}
Let $G\in\Db(X,\alpha)$ be a classical generator.
For any $R>0$, there exists a constant $C>0$ such that
\[
\hom(G,E)\leq C
\]
for any $E\in\Db(X,\alpha)$ with $m_\sigma(E)\leq R$.
\end{prop}

\begin{proof}[Proof of Proposition~\ref{proposition:proper-moduli}]
By \cite[Corollary~6.5]{bergh-schnurer},
$\Db(X,\alpha)$ is equivalent to an admissible
subcategory of the bounded derived category of
a Brauer--Severi variety over $X$.
In particular, $\Db(X,\alpha)$ admits a classical
generator by
\cite[Corollary~3.1.2]{bondal-van-den-bergh}.
Hence the assertion follows from
Proposition~\ref{proposition:mass-bound} and
\cite[Proposition~2.1]{NTT}.
\end{proof}

\begin{cor}\label{corollary:stable-moduli}
Suppose that
$\cM_\sigma(v,\phi)=\cM_\sigma^s(v,\phi)\neq\emptyset$.
Then
\[
\cM_\sigma(v,\phi)\to M_\sigma(v,\phi)
\]
is a $\bG_m$-gerbe and $M_\sigma(v,\phi)$ is a smooth
proper algebraic space of pure dimension $v^2+2$.
\end{cor}

\begin{proof}
By Proposition~\ref{proposition:proper-moduli},
$\cM_\sigma(v,\phi)$ is an open substack of $s\cM(v)$.
Hence it is a $\bG_m$-gerbe over an open subspace
$U\subset sM(v)$.
Since $\bG_m$ is linearly reductive, $U$ is a good
moduli space of $\cM_\sigma(v,\phi)$ by
\cite[Proposition~4.7 and Example~8.3]{alper}.
By the uniqueness of good moduli spaces
\cite[Theorem~6.6]{alper}, we have
$M_\sigma(v,\phi)\simeq U$.
The assertion follows from
\eqref{eq:dimension-simple-moduli} and
Proposition~\ref{proposition:proper-moduli}.
\end{proof}

We prove Proposition~\ref{proposition:mass-bound}
in the next subsection.

\subsection{Bounding morphisms by mass}
\label{subsection:mass}

Let $\sigma=(Z,\sP)\in\Stab(X,\alpha)$.
For $E,F\in\Db(X,\alpha)$, we set
\[
\Delta_\sigma(E,F)\defeq
\Image\bigl(\overline{Z(E)}Z(F)\bigr).
\]
If $E$ and $F$ are $\sigma$-semistable objects
of phases $\phi_1,\phi_2$, respectively, satisfying
$\phi_1<\phi_2<\phi_1+1$, then
\begin{equation}\label{eq:delta-positive}
0<\Delta_\sigma(E,F)\leq |Z(E)||Z(F)|.
\end{equation}

\begin{lem}\label{lemma:cone}
Let $E,F\in\Db(X,\alpha)$ be $\sigma$-stable objects
of phases $\phi_1,\phi_2$, respectively, such that
$\phi_1<\phi_2<\phi_1+1$.
Let $C$ be the cone of a nonzero morphism
$f\colon E\to F$ and let $A_1,\ldots,A_n$
be the $\sigma$-stable factors of $C$.
Then we have
\[
\Delta_\sigma(E,F)
=\sum_{i=1}^n\Delta_\sigma(E,A_i)
\]
and
\[
\phi_2<\phi_\sigma(A_i)<\phi_1+1
\]
for any $1\leq i\leq n$.
\end{lem}

\begin{proof}
The desired equality follows by multiplying
\[
Z(F)-Z(E)=\sum_{i=1}^n Z(A_i)
\]
by $\overline{Z(E)}$ and taking imaginary parts.

Since $F,E[1]\in\sP((\phi_1,\phi_1+1])$ and $f\neq 0$,
the exact triangle
\[
E\xrightarrow{f}F\to C\xrightarrow{p}E[1]
\]
induces a nonsplit short exact sequence
\begin{equation}\label{eq:cone}
0\to F\to C\xrightarrow{p}E[1]\to 0
\end{equation}
in the heart $\sP((\phi_1,\phi_1+1])$.
In particular, $C\in\sP([\phi_2,\phi_1+1])$.

Suppose that $\phi_\sigma^+(C)=\phi_1+1$.
There exists a $\sigma$-stable subobject
$i\colon A\hookrightarrow C$ of phase $\phi_1+1$.
Applying $\Hom(A,-)$ to \eqref{eq:cone}, we obtain
an exact sequence
\[
0\to\Hom(A,F)\to\Hom(A,C)
\xrightarrow{p_*}\Hom(A,E[1]).
\]
Since $\Hom(A,F)=0$, the composition $p\circ i$
is nonzero.
As $A$ and $E[1]$ are $\sigma$-stable of the same
phase, $p\circ i$ is an isomorphism.
Hence the morphism
$i\circ(p\circ i)^{-1}\colon E[1]\to C$
is a section of $p$, contradicting the fact that
\eqref{eq:cone} does not split.
Similarly, $\phi_\sigma^-(C)>\phi_2$.
\end{proof}

\begin{lem}\label{lemma:stable-cones}
Let $E,F\in\Db(X,\alpha)$ be $\sigma$-stable objects
of phases $\phi_1,\phi_2$, respectively, such that
$\phi_1<\phi_2<\phi_1+1$ and $\Hom(E,F)\neq 0$.
If the cone of every nonzero morphism $E\to F$
is $\sigma$-stable, then
\[
\hom(E,F)\leq (v(F)-v(E))^2+3.
\]
\end{lem}

\begin{proof}
Let $P\defeq\bP(\Hom(E,F))$ be the projective space
of lines in $\Hom(E,F)$.
The tautological inclusion
\[
\cO_P(-1)\hookrightarrow\cO_P\otimes\Hom(E,F)
\]
and the evaluation morphism
$\Hom(E,F)\otimes E\to F$ induce a morphism
\[
\cO_P(-1)\boxtimes E\to\cO_P\boxtimes F.
\]
Taking the mapping cone, we obtain an exact triangle
\begin{equation}\label{eq:universal-cone}
\cO_P(-1)\boxtimes E
\to\cO_P\boxtimes F
\to\cC
\to\cO_P(-1)\boxtimes E[1].
\end{equation}
The fiber of $\cC$ at $[f]\in P$ is the mapping
cone of $f$.
Hence $\cC$ is a family of $\sigma$-stable objects
of Mukai vector $w\defeq v(F)-v(E)$ and induces
a morphism
\[
g \colon P\to sM(w).
\]

Let $[C_0]\in sM(w)$ be a closed point in the image
of $g$.
We show that the fiber $T\defeq g^{-1}([C_0])$
is zero-dimensional.
Since $s\cM(w)\to sM(w)$ is a $\bG_m$-gerbe,
there exists a line bundle $L$ on $T$ such that
\[
\cC|_{T\times X}\simeq L\boxtimes C_0.
\]
For any $m\in\bZ$, restricting
\eqref{eq:universal-cone} to $T\times X$
and twisting by $\cO_T(m)$, we obtain
an exact triangle
\begin{equation}\label{eq:restricted-cone}
\cO_T(m-1)\boxtimes E
\to\cO_T(m)\boxtimes F
\to L(m)\boxtimes C_0
\to\cO_T(m-1)\boxtimes E[1].
\end{equation}
Let $q\colon T\times X\to X$ be the projection.
Applying $\mathbf{R}q_*$ to \eqref{eq:restricted-cone}
and using flat base change and the projection formula,
we obtain
\[
\chi(L(m))[C_0]
=\chi(\cO_T(m))[F]-\chi(\cO_T(m-1))[E]
\]
in $K_0(X,\alpha)$.
Substituting $[C_0]=[F]-[E]$ and applying $Z$,
we obtain
\[
(\chi(L(m))-\chi(\cO_T(m)))Z(F)
=(\chi(L(m))-\chi(\cO_T(m-1)))Z(E).
\]
By \eqref{eq:delta-positive},
$Z(E)$ and $Z(F)$ are linearly independent over $\bR$.
Hence both coefficients vanish and we obtain
\[
\chi(\cO_T(m))=\chi(L(m))=\chi(\cO_T(m-1))
\]
for any $m\in\bZ$.
Thus the Hilbert polynomial of $T$ is constant,
and hence $\dim T=0$.
Therefore, by \eqref{eq:dimension-simple-moduli},
we have
\[
\hom(E,F)-1
=\dim P\leq\dim_{[C_0]}sM(w)=w^2+2.
\]
\end{proof}

\begin{lem}\label{lemma:stable-mass-bound}
Suppose that $\sigma$ is algebraic.
For any $R>0$, there exists a constant $C>0$
such that
\[
\hom(E,F)\leq C
\]
for any $\sigma$-stable objects $E,F\in\Db(X,\alpha)$
satisfying
\[
m_\sigma(E),m_\sigma(F)\leq R,\qquad
0<\phi_\sigma(F)-\phi_\sigma(E)<1.
\]
\end{lem}

\begin{proof}
Since $\sigma$ is algebraic, the image of
$\Delta_\sigma$ is contained in a discrete subgroup
of $\bR$.
By \eqref{eq:delta-positive}, for $E$ and $F$
as in the statement of the lemma, we have
\[
0<\Delta_\sigma(E,F)\leq R^2.
\]

Suppose that the assertion is false.
Then there exist $R>0$ and a sequence of pairs
of $\sigma$-stable objects $(E_n,F_n)$ such that
\[
m_\sigma(E_n),m_\sigma(F_n)\leq R,\quad
0<\phi_\sigma(F_n)-\phi_\sigma(E_n)<1
\]
for any $n\in\bZ_{>0}$ and
\begin{equation}\label{eq:hom-divergence}
\lim_{n\to\infty}\hom(E_n,F_n)=\infty.
\end{equation}
After passing to a subsequence, we may assume that
$\Delta_\sigma(E_n,F_n)=k$
for some $k>0$ independent of $n$.
Among all such choices of $R$ and sequences $(E_n,F_n)$, we choose one for which $k$ is minimal.

By the support property, there are only finitely many
possibilities for $v(E_n)$ and $v(F_n)$.
Hence, by \eqref{eq:hom-divergence}, we have
\[
\hom(E_n,F_n)
>(v(F_n)-v(E_n))^2+3
\]
for all sufficiently large $n$.
By Lemma~\ref{lemma:stable-cones}, there exists
a nonzero morphism $f_n\colon E_n\to F_n$
whose cone $C_n$ is not $\sigma$-stable.
By \eqref{eq:mass-triangle}, we have
\[
m_\sigma(C_n)\leq m_\sigma(E_n)+m_\sigma(F_n)
\leq 2R.
\]
Hence, by Remark~\ref{remark:stable-factors},
there exists a positive integer $N$ such that
the number of $\sigma$-stable factors of $C_n$
is at most $N$ for all sufficiently large $n$.

We choose a $\sigma$-stable factor $A_n$ of $C_n$ that
maximizes $\hom(E_n,A_n)$.
By the simplicity of $E_n$ and the choice of $A_n$,
we have
\begin{align*}
\hom(E_n,F_n)
&\leq 1+\hom(E_n,C_n)\\
&\leq 1+N\hom(E_n,A_n).
\end{align*}
Hence, by \eqref{eq:hom-divergence}, we obtain
\[
\lim_{n\to\infty}\hom(E_n,A_n)=\infty.
\]

Since $C_n$ is not $\sigma$-stable, it follows from
Lemma~\ref{lemma:cone} and \eqref{eq:delta-positive}
that
\[
0<\phi_\sigma(A_n)-\phi_\sigma(E_n)<1
\]
and
\[
0<\Delta_\sigma(E_n,A_n)
<\Delta_\sigma(E_n,F_n)=k.
\]
After passing to a subsequence, we have
$\Delta_\sigma(E_n,A_n)=k'$
for some $0<k'<k$.
Since $m_\sigma(E_n),m_\sigma(A_n)\leq 2R$,
this contradicts the minimality of $k$.
\end{proof}

Proposition~\ref{proposition:mass-bound} is an immediate
consequence of the following stronger statement.

\begin{prop}\label{proposition:general-mass-bound}
Let $\sigma\in\Stab(X,\alpha)$.
For any $R>0$, there exists a constant $C>0$
such that
\[
\hom(E,F)\leq C
\]
for any $E,F\in\Db(X,\alpha)$ satisfying
\[
m_\sigma(E),m_\sigma(F)\leq R.
\]
\end{prop}

\begin{proof}
By Remark~\ref{remark:generic-stability},
we may choose an algebraic stability condition
$\tau\in\Stab(X,\alpha)$ with $d(\sigma,\tau)<\infty$.
By \eqref{eq:Bridgeland-metric}, we have
\[
m_\tau(E)\leq e^{d(\sigma,\tau)}m_\sigma(E)
\]
for any $E\in\Db(X,\alpha)$.
Hence we may assume that $\sigma$ is algebraic.

Let $E,F\in\Db(X,\alpha)$ satisfy
$m_\sigma(E),m_\sigma(F)\leq R$.
Let $A_1,\ldots,A_m$ and $B_1,\ldots,B_n$ be the
$\sigma$-stable factors of $E$ and $F$, respectively.
We have
\[
\hom(E,F)
\leq\sum_{i=1}^m\sum_{j=1}^n
\hom(A_i,B_j).
\]
By Remark~\ref{remark:stable-factors}, $m$ and $n$
are bounded independently of $E$ and $F$.
Since $m_\sigma(A_i),m_\sigma(B_j)\leq R$
for all $i$ and $j$, it suffices to prove the
assertion for $\sigma$-stable objects.

Suppose that $E$ and $F$ are $\sigma$-stable.
First, consider the case
$\phi_\sigma(F)<\phi_\sigma(E)+1$.
If $\phi_\sigma(F)\leq\phi_\sigma(E)$,
then $\hom(E,F)\leq 1$ by stability.
Otherwise, the assertion follows from
Lemma~\ref{lemma:stable-mass-bound}.

Next, suppose that $\phi_\sigma(F)>\phi_\sigma(E)+1$.
By Serre duality, we have
\[
\Hom(E,F)\simeq\Hom(F,E[2])^\vee.
\]
Since $\phi_\sigma(E[2])<\phi_\sigma(F)+1$
and $m_\sigma(E[2])=m_\sigma(E)$,
the assertion follows by applying the previous case
to $F$ and $E[2]$.

Finally, suppose that $\phi_\sigma(F)=\phi_\sigma(E)+1$.
By stability and Serre duality, we have
\[
\Ext^i(E,F)=0
\]
for $i\notin\{-1,0,1\}$.
Hence, by \eqref{eq:HRR} and Serre duality, we have
\begin{align*}
\hom(E,F)
&=-(v(E),v(F))+\hom(E,F[-1])+\hom(F,E[1])\\
&\leq -(v(E),v(F))+2.
\end{align*}
The right-hand side is bounded by the support property.
\end{proof}

\section{Transitivity}
\label{section:transitivity}

\subsection{Existence of stable isotropic objects}

Let $(X,\alpha)$ be a twisted K3 surface.
We recall the following result.

\begin{prop}[{\cite[Proposition~2.9]{HMS}}]
\label{proposition:semi-rigid}
Let $E\in\Db(X,\alpha)$ be a semi-rigid object.
For any $\sigma\in\Stab(X,\alpha)$,
every $\sigma$-stable factor of $E$ is either
spherical or semi-rigid.
Moreover, at most one $\sigma$-stable factor of $E$ is semi-rigid, and if such a factor exists, it occurs with multiplicity one.
\end{prop}

We establish the existence of stable isotropic objects.

\begin{prop}\label{proposition:isotropic-object}
For any $\sigma\in\Stab(X,\alpha)$, there exists
a $\sigma$-stable object $E\in\Db(X,\alpha)$
with $v(E)^2=0$.
\end{prop}
\begin{proof}
Since $\Delta(X,\alpha)$ is countable,
it follows from Lemma~\ref{lemma:orthogonality}
that there are at most countably many
$\sigma$-stable spherical objects up to isomorphism.

By Proposition~\ref{proposition:semi-rigid},
for any closed point $x\in X$,
every $\sigma$-stable factor of $\cO_x$ is either
spherical or semi-rigid.
Suppose that all these factors are spherical. 
Then the classes $[\cO_x]\in K_0(X,\alpha)$
belong to the countable subgroup generated by
the classes of $\sigma$-stable spherical objects.

Let $V$ be an $\alpha$-twisted locally free sheaf
of rank $r>0$ on $X$.
Consider the group homomorphism
\[
K_0(X,\alpha)\to\mathrm{CH}_0(X)_{\bQ},
\quad
[E]\mapsto\mathrm{ch}_2(V^\vee\otimes E).
\]
For any closed point $x\in X$, we have
$\mathrm{ch}_2(V^\vee\otimes\cO_x)=r[x]$.
Since $\mathrm{CH}_0(X)$ is torsion-free by
\cite[Chapter~12, Theorem~1.3]{huybrechts-k3},
the set
\[
\{[x]\mid x\in X(\bC)\}\subset\mathrm{CH}_0(X)
\]
is countable.
This contradicts Mumford's theorem 
\cite[Lemma~1.4]{sheridan-smith}.

Hence there exists a closed point $x\in X$
such that $\cO_x$ has a semi-rigid
$\sigma$-stable factor $E$.
By \eqref{eq:self-ext}, we have $v(E)^2=0$.
\end{proof}

\subsection{Moduli spaces of stable isotropic objects}

We explain how to construct a Fourier--Mukai
transform as in Proposition~\ref{proposition:reduction}.

\begin{prop}\label{proposition:isotropic-moduli}
Let $\sigma=(Z,\sP)\in\Stab(X,\alpha)$ and fix
$v\in N(X,\alpha)$ and $\phi\in\bR$ such that
$v^2=0$ and $Z(v)\in\bR_{>0}e^{\mathrm{i}\pi\phi}$.
Suppose that
\[
\cM_\sigma(v,\phi)=\cM_\sigma^s(v,\phi)\neq\emptyset.
\]
Then there exist a twisted K3 surface $(Y,\beta)$
and a Fourier--Mukai transform
\[
\Phi\colon\Db(Y,\beta)\simto\Db(X,\alpha)
\]
such that $\Phi_*^{-1}\sigma$ is geometric.
\end{prop}

\begin{proof}
Let $Y$ be a connected component of $M_\sigma(v,\phi)$.
By Corollary~\ref{corollary:stable-moduli}
and \cite[Th\'eor\`eme~4.7]{Artin},
$Y$ is a smooth projective surface.

Let $\beta\in\Br(Y)$ be the inverse of the class
of the $\bG_m$-gerbe
\[
\cM_\sigma(v,\phi)\times_{M_\sigma(v,\phi)}Y\to Y.
\]
By \cite[Corollary~5.8]{bergh-schnurer},
we obtain a twisted universal family
\[
\cU\in\Db(Y\times X,\beta^{-1}\boxtimes\alpha).
\]
We claim that the Fourier--Mukai functor
\[
\Phi_{\cU}\colon\Db(Y,\beta)\to\Db(X,\alpha)
\]
is an equivalence.
For any closed point $[E]\in Y$, we have
$\Phi_{\cU}(\cO_{[E]})\simeq E$.
Since $v^2=0$, it follows from
Lemma~\ref{lemma:orthogonality} that
$\RHom(E,F)=0$
for any distinct closed points $[E],[F]\in Y$.
Moreover, by stability and Serre duality,
$\Hom(E,E)\simeq\bC$ and $\Ext^i(E,E)=0$
for $i\notin[0,2]$.
Thus $\Phi_{\cU}$ is fully faithful by
Lemma~\ref{lemma:fully-faithful}.
Since $\Db(X,\alpha)$ is an indecomposable
$2$-Calabi--Yau category, $\Phi_{\cU}$ is an equivalence.

In particular, $\Db(Y,\beta)$ is a $2$-Calabi--Yau
category and hence $Y$ is either a K3 surface
or an abelian surface.
The latter is excluded by comparing the ranks
of the Mukai lattices \cite[Remark~6.6]{Per}.

Finally, $(\Phi_{\cU})^{-1}_*\sigma$ is geometric
since $\Phi_{\cU}(\cO_{[E]})$ is $\sigma$-stable
of phase $\phi$ for any closed point $[E]\in Y$.
\end{proof}

\subsection{Proof of the main theorem}

First, we prove the following proposition.

\begin{prop}\label{proposition:geometric}
Let $\sigma\in\Stab(X,\alpha)$ be a generic stability
condition.
Then there exist a twisted K3 surface $(Y,\beta)$
and a Fourier--Mukai transform
\[
\Phi\colon\Db(Y,\beta)\simto\Db(X,\alpha)
\]
such that $\Phi_*^{-1}\sigma$ is geometric.
\end{prop}

\begin{proof}
By Proposition~\ref{proposition:isotropic-object},
there exists a $\sigma$-stable object $E$ of phase
$\phi\in\bR$ with $v(E)^2=0$.
Write $v(E)=mv_0$ for some primitive Mukai vector
$v_0\in N(X,\alpha)$ and $m\in\bZ_{>0}$.
We choose $E$ so that $m$ is minimal.
We claim that
\[
\cM_\sigma(mv_0,\phi)=\cM_\sigma^s(mv_0,\phi).
\]

Let $F$ be a $\sigma$-semistable object of Mukai
vector $mv_0$ and phase $\phi$.
Let $A_1,\ldots,A_n$ be the Jordan--H\"older factors
of $F$ in $\sP(\phi)$.
By Remark~\ref{remark:generic-stability}
and the primitivity of $v_0$, we have
$v(A_i)=m_i v_0$ for some $m_i\in\bZ_{>0}$.
By the minimality of $m$, we obtain $m_i\geq m$
for all $1 \leq i \leq n$.
Thus
\[
m=\sum_{i=1}^n m_i\geq nm,
\]
and hence $n=1$.
This proves the claim.
The assertion follows from
Proposition~\ref{proposition:isotropic-moduli}.
\end{proof}

We are ready to prove the main theorem.

\begin{proof}[Proof of Theorem~\ref{theorem:main}]
Let $\Sigma$ be a connected component of
$\Stab(X,\alpha)$.
By Remark~\ref{remark:generic-stability},
$\Sigma$ contains a generic stability condition.
The assertion follows from
Propositions~\ref{proposition:reduction}
and~\ref{proposition:geometric}.
\end{proof}


\begin{thebibliography}{Huy16}

\bibitem[Alp]{alper}
J.~Alper,
\emph{Good moduli spaces for Artin stacks},
Ann. Inst. Fourier (Grenoble) \textbf{63} (2013),
no.~6, 2349--2402.

\bibitem[Art]{Artin}
M.~Artin,
\emph{Th\'eor\`emes de repr\'esentabilit\'e pour les
espaces alg\'ebriques},
S\'eminaire de Math\'ematiques Sup\'erieures, vol.~44,
Presses de l'Universit\'e de Montr\'eal,
Montr\'eal, 1973.

\bibitem[Baj]{baji}
B.~Baji,
\emph{Stability conditions and deformations of
$2$-Calabi--Yau categories},
preprint, \href{https://hexagonmath.org/2612.03261v1}%
{Hexagon:2612.03261v1} (2026).


\bibitem[Bay]{Bay}
A.~Bayer,
\emph{A short proof of the deformation property of Bridgeland stability conditions},
Math. Ann. \textbf{375} (2019), 1597--1613.

\bibitem[BB]{bayer-bridgeland}
A.~Bayer and T.~Bridgeland,
\emph{Derived automorphism groups of K3 surfaces of Picard rank 1},
Duke Math. J. \textbf{166} (2017), no.~1, 75--124.

\bibitem[BM]{bayer-macri-mmp}
A.~Bayer and E.~Macr\`i,
\emph{MMP for moduli of sheaves on K3s via wall-crossing:
nef and movable cones, Lagrangian fibrations},
Invent. Math. \textbf{198} (2014), no.~3, 505--590.

\bibitem[BS]{bergh-schnurer}
D.~Bergh and O.~M.~Schn\"urer,
\emph{Decompositions of derived categories of gerbes
and of families of Brauer--Severi varieties},
Doc. Math. \textbf{26} (2021), 1465--1500.

\bibitem[BVdB]{bondal-van-den-bergh}
A.~I.~Bondal and M.~Van den Bergh,
\emph{Generators and representability of functors in
commutative and noncommutative geometry},
Mosc. Math. J. \textbf{3} (2003), no.~1, 1--36.


\bibitem[Bri07]{bridgeland-stability}
T.~Bridgeland,
\emph{Stability conditions on triangulated categories},
Ann. of Math. (2) \textbf{166} (2007), no.~2, 317--345.

\bibitem[Bri08]{bridgeland-k3}
T.~Bridgeland,
\emph{Stability conditions on K3 surfaces},
Duke Math. J. \textbf{141} (2008), no.~2, 241--291.

\bibitem[CS]{CS}
A.~Canonaco and P.~Stellari,
\emph{Twisted Fourier--Mukai functors},
Adv. Math. \textbf{212} (2007), no.~2, 484--503.

\bibitem[C\u{a}l]{caldararu}
A.~C\u{a}ld\u{a}raru,
\emph{Nonfine moduli spaces of sheaves on K3 surfaces},
Int. Math. Res. Not. \textbf{2002} (2002),
no.~20, 1027--1056.


\bibitem[FLL]{FLL}
Y.-W.~Fan, T.-J.~Lee, and C.~Li,
\emph{Contractibility of stability spaces of K3 categories I:
A convexity criterion},
\href{https://arxiv.org/abs/2612.42107}{arXiv:2612.42107}.

\bibitem[HLR]{halpern-leistner-robotis-augmented}
D.~Halpern-Leistner and A.-A.~Robotis,
\emph{The space of augmented stability conditions},
\href{https://arxiv.org/abs/2501.00710v2}{arXiv:2501.00710v2}.

\bibitem[Huy16]{huybrechts-k3}
D.~Huybrechts,
\emph{Lectures on K3 surfaces},
Cambridge Studies in Advanced Mathematics, vol.~158,
Cambridge University Press, Cambridge, 2016.

\bibitem[HMS]{HMS}
D.~Huybrechts, E.~Macr\`i, and P.~Stellari,
\emph{Stability conditions for generic K3 categories},
Compos. Math. \textbf{144} (2008), no.~1, 134--162.

\bibitem[HS05]{huybrechts-stellari}
D.~Huybrechts and P.~Stellari,
\emph{Equivalences of twisted K3 surfaces},
Math. Ann. \textbf{332} (2005), no.~4, 901--936.

\bibitem[HS06]{HS06}
D.~Huybrechts and P.~Stellari,
\emph{Proof of C\u{a}ld\u{a}raru's conjecture},
in Moduli spaces and arithmetic geometry,
Adv. Stud. Pure Math. \textbf{45} (2006), 31--42.

\bibitem[Ike]{ikeda}
A.~Ikeda,
\emph{Mass growth of objects and categorical entropy},
Nagoya Math. J. \textbf{244} (2021), 136--157.


\bibitem[KS]{kontsevich-soibelman}
M.~Kontsevich and Y.~Soibelman,
\emph{Stability structures, motivic Donaldson--Thomas invariants
and cluster transformations},
\href{https://arxiv.org/abs/0811.2435}{arXiv:0811.2435}.



\bibitem[NTT]{NTT}
H.~Nuer, T.~Tajakka, and S.~Tirabassi,
\emph{Projectivity of Bridgeland moduli spaces on twisted varieties},
\href{https://arxiv.org/abs/2612.35369}{arXiv:2612.35369}.

\bibitem[Per]{Per}
A.~Perry,
\emph{The integral Hodge conjecture for two-dimensional Calabi--Yau categories},
Compos. Math. \textbf{158} (2022), no.~2, 287--333.

\bibitem[Rei]{Rei}
E.~Reinecke,
\emph{Autoequivalences of twisted K3 surfaces},
Compos. Math. \textbf{155} (2019), no.~5, 912--937.

\bibitem[SS]{sheridan-smith}
N.~Sheridan and I.~Smith,
\emph{Rational equivalence and Lagrangian tori on K3 surfaces},
Comment. Math. Helv. \textbf{95} (2020), no.~2, 301--337.

\end{thebibliography}
\end{document}